\documentclass[12pt]{amsart}
\usepackage[all]{xy}
\usepackage[mathscr]{euscript}
\usepackage{hyperref}
\hypersetup{colorlinks=true,urlcolor=blue,citecolor=blue,linkcolor=blue}
\usepackage{courier}
\usepackage{amsmath,amscd,amssymb,amsthm,latexsym,longtable,diagram}
\usepackage{graphicx}
\usepackage{array}
\usepackage{color}
\usepackage{enumerate}
\usepackage{nicefrac}
\usepackage{listings}
\usepackage{latexsym,bm,bbm,mathrsfs}
\usepackage{hyperref,graphicx, enumerate}
\usepackage{epsfig, xcolor, graphicx}
\usepackage[shortlabels]{enumitem}
\usepackage{indentfirst, setspace}
\usepackage{tikz-cd}

\allowdisplaybreaks
\usepackage{caption}
\usepackage{cancel}
\usepackage[normalem]{ulem}

\usetikzlibrary{calc,matrix,arrows,decorations.markings}

\newcommand{\bbz}{\mathbb{Z}}
\newcommand{\bbq}{\mathbb{Q}}

\newcommand{\bbc}{\mathbb{C}}

\newcommand{\Gal}{\mathrm{Gal}}

\newcommand{\mat}{\begin{pmatrix}}
\newcommand{\emat}{\end{pmatrix}}
\newcommand{\rank}{\mathrm{rank}}

\newtheorem{theorem}{Theorem}[section]

\newtheorem{corollary}[theorem]{Corollary}
\newtheorem{lemma}[theorem]{Lemma}
\newtheorem{rmk}[theorem]{Remark}

\begin{document}
 \title[Moments of the number of integral points on quadratic twists]
{Moments of the number of integral points on quadratic twists of elliptic curves}

\author{Seokhyun Choi}

\address{
Dept. of Mathematical Sciences, KAIST,
291 Daehak-ro, Yuseong-gu,
Daejeon 34141, South Korea
}
\email{sh021217@kaist.ac.kr}

\date{\today}
\subjclass[2020]{Primary 11G05}
\keywords{Elliptic curves, Quadratic twists, Integral points, Moments}

\begin{abstract}
We study moments of the number of integral points on the quadratic twists $E_D : y^2=x^3+D^2Ax+D^3B$ of a fixed elliptic curve $E:y^2=x^3+Ax+B$ over $\bbq$. Excluding rational $2$-torsion points, we prove that the analytic rank one contribution to every fixed moment tends to zero. Under Goldfeld's conjecture, we prove the same conclusion over the full family. We also estimate moments of the number of integral points in prescribed height ranges.
\end{abstract}

\maketitle

\section{Introduction}\label{sec:introduction}

Let $E/\bbq$ be an elliptic curve defined by the Weierstrass equation
\[E:y^2=x^3+Ax+B,\qquad A,B\in\bbz.\]
In 1929, Siegel~\cite{Siegel} proved that $E(\bbz)$ is finite. A natural question is how the number of integral points varies in a family. We study this using averages and higher moments.

In this paper, we focus on the quadratic twist family of a fixed elliptic curve $E$. For each nonzero squarefree integer $D$, consider the quadratic twist of $E$ by $D$,
\[E_D:y^2=x^3+D^2Ax+D^3B.\]
In \cite{Choi}, we proved that 
\[\lvert E_D(\bbz) \rvert \ll 4^{\rank(E_D/\bbq)}\]
for sufficiently large $\lvert D\rvert$, depending on $A,B$. Combined with Smith's exponential moment bounds~\cite{Smith}, this gives a bounded average for the number of integral points in the quadratic twist family.

We continue this study by investigating higher moments of the number of integral points. Rational $2$-torsion gives a fixed contribution to these counts. By Gauss's lemma, every rational root $\alpha$ of $x^3+Ax+B$ is an integer. Thus each affine rational $2$-torsion point $(\alpha,0)$ on $E$ gives an integral point $(D\alpha,0)$ on every twist $E_D$. Put
\[t=\lvert E(\bbq)[2]\rvert-1\in\{0,1,3\}.\]
Then every twist $E_D$ has exactly $t$ such integral points. We will exclude these $t$ integral points when studying higher moments.

We first fix some notation. For each nonzero squarefree integer $D$, write
\[I_D=\lvert E_D(\bbz)\rvert,\qquad r_D=\rank E_D(\bbq),\]
and put
\[E_D(\bbz)^*=E_D(\bbz)\setminus E_D(\bbq)[2],\qquad J_D=\lvert E_D(\bbz)^*\rvert.\]
Then
\[I_D=J_D+t.\]
Next, applying \cite[Theorem~1.1]{Choi}, we fix an absolute constant $M>1$ and a threshold $D_0=D_0(A,B)$ such that
\[I_D\leq M \cdot 4^{r_D},\qquad \lvert D \rvert >D_0.\]
Enlarge $D_0$, if necessary, so that $E_D(\bbq)_{\mathrm{tors}}=E_D(\bbq)[2]$ for $\lvert D\rvert>D_0$. Finally, define
\[\mathcal{D}(X)=\{D\in\bbz\:|\:D\text{ is squarefree},\ D_0<\lvert D \rvert \leq X\},\qquad N(X)=\lvert\mathcal{D}(X)\rvert \asymp X.\]

We now review earlier work on averages and higher moments. For the full family of elliptic curves over $\bbq$ ordered by naive height, Alp\"oge~\cite{Alpoge} bounded the average of the number of integral points. Kim~\cite{Kim2018} obtained another proof using descent. Alp\"oge and Ho~\cite{AlpogeHo} bounded the second moment in the same family.

For the congruent number curves
\[E_D:y^2=x^3-D^2x,\]
Chan~\cite[Theorem~1.4]{Chan2024} proved that, for every $\epsilon>0$,
\[\frac{\lvert\{D\in\mathcal{D}(X)\:|\:J_D>0\}\rvert}{N(X)}\ll_{\epsilon}(\log X)^{-1/4+\epsilon}.\]
From this density estimate, she deduced~\cite[Theorem~1.3]{Chan2024} that, for every fixed $k>0$ and $\epsilon>0$,
\[\frac{1}{N(X)}\sum_{D\in\mathcal{D}(X)}J_D^k\ll_{k,\epsilon}(\log X)^{-1/4+\epsilon}.\]

Browning and Chan~\cite[Theorems~2.1--2.3]{BC25} proved density estimates for general quadratic twist families. They proved that, for every $\epsilon>0$, 
\[\frac{\lvert\{D\in\mathcal{D}(X)\:|\:J_D>0\}\rvert}{N(X)}\ll_{A,B,\epsilon}
\begin{cases}
(\log X)^{-1/3}\log\log X,&t=0,\\[2pt]
(\log X)^{-1/8}\log\log X,&t=1,\\[2pt]
(\log X)^{-1/8+\epsilon},&t=3.
\end{cases}\]
From these density estimates, they deduced~\cite[Theorem~2.4]{BC25} that, for every positive integer $k \ll_{A,B,\epsilon} \log\log\log X$ and $\epsilon>0$, 
\[\frac{1}{N(X)}\sum_{D\in\mathcal{D}(X)}J_D^k\ll_{A,B,\epsilon}
\begin{cases}
(\log X)^{-1/3+\epsilon},&t=0,\\[2pt]
(\log X)^{-1/8+\epsilon},&t=1 \text{ or } 3.
\end{cases}\]
These bounds are unconditional for $t=0$ and $t=3$, and in certain cases with $t=1$. For the remaining cases, both the density and moment estimates depend on the weak Hall--Lang conjecture; see Remark~\ref{rmk:previous-results}.

In the quadratic twist family of any fixed elliptic curve $E$, we prove unconditionally that the analytic rank one contribution to each moment of $J_D$ tends to zero. Under Goldfeld's conjecture, these moments tend to zero over the full quadratic twist family.

For each nonzero squarefree integer $D$, write 
\[r_{\mathrm{an}}(E_D)=\mathrm{ord}_{s=1}L(E_D,s).\]
Define 
\[\mathcal{D}_i(X) =\{D\in\mathcal{D}(X)\:|\:r_{\mathrm{an}}(E_D)=i\},\qquad p_i(X)=\frac{\lvert\mathcal{D}_i(X)\rvert}{N(X)},\qquad i=0,1,\]
\[\mathcal E(X)=\{D\in\mathcal{D}(X)\:|\:r_{\mathrm{an}}(E_D) \geq 2\},\qquad \eta(X)=\frac{\lvert \mathcal E(X) \rvert}{N(X)}.\]

Recall that Goldfeld's conjecture~\cite{Goldfeld1979} predicts that quadratic twists of analytic rank zero and one each have density $1/2$. In our notation,
\[p_0(X)\longrightarrow\frac12,\qquad p_1(X)\longrightarrow\frac12,\qquad \eta(X)\longrightarrow0.\]
A proof of this conjecture has recently been claimed by OpenAI~\cite{OpenAIGoldfeld2026}.

If $D\in\mathcal{D}_0(X)$, then analytic rank zero implies $r_D=0$, so every rational point on $E_D$ is torsion. By our choice of $D_0$, we therefore have $E_D(\bbq)=E_D(\bbq)[2]$. Thus $J_D=0$, and $\mathcal{D}_0(X)$ contributes nothing to the moments of $J_D$.

We now bound the moments of $J_D$ over $\mathcal{D}_1(X)$, normalized by $N(X)$.

\begin{theorem}\label{thm:rank-one-moments}
For every $\epsilon>0$, there exists $X_0(A,B,\epsilon)$ such that
\[\frac{1}{N(X)}\sum_{D\in\mathcal{D}_1(X)}J_D^k \leq (4M)^k
\begin{cases} 
(\log X)^{-1/3+\epsilon},&t=0,\\[2pt] 
(\log X)^{-1/8+\epsilon},&t=1\text{ or }3 
\end{cases}\]
for all $X\geq X_0(A,B,\epsilon)$ and every integer $k\geq1$.
\end{theorem}

We use Theorem~\ref{thm:rank-one-moments} to estimate the moments of $J_D$ over the full family $\mathcal{D}(X)$.

\begin{corollary}\label{cor:full-family-moments}
There exists a constant $L=L(A,B)>1$ with the following property. For every $\epsilon>0$, there exists $X_0(A,B,\epsilon)$ such that
\[\begin{aligned} 
\frac{1}{N(X)}\sum_{D\in\mathcal{D}(X)}J_D^k &\leq (4M)^k
\begin{cases} 
(\log X)^{-1/3+\epsilon},&t=0,\\[2pt] 
(\log X)^{-1/8+\epsilon},&t=1\text{ or }3 
\end{cases}\\ 
&\quad+\exp(Lk^2)\sqrt{\eta(X)} 
\end{aligned}\]
for all $X\geq X_0(A,B,\epsilon)$ and every integer $k$ satisfying $1\leq k\leq L^{-1}\log\log\log X$.
\end{corollary}

Together with the identity $I_D=J_D+t$, Corollary~\ref{cor:full-family-moments} gives the following limits.

\begin{corollary}\label{cor:goldfeld-moments}
Suppose that $\eta(X)\to0$ as $X\to\infty$. Then, 
\[\lim_{X\to\infty}\frac{1}{N(X)}\sum_{D\in\mathcal{D}(X)}J_D^k=0,\qquad \lim_{X\to\infty}\frac{1}{N(X)}\sum_{D\in\mathcal{D}(X)}I_D^k=t^k\]
for every integer $k\geq1$. In particular, both limits hold under Goldfeld's conjecture. 
\end{corollary}

\begin{rmk}\label{rmk:previous-results}
The moment limits in Corollary~\ref{cor:goldfeld-moments} already follow from Browning and Chan~\cite[Theorems~2.1, 2.2, and~2.4]{BC25} without assuming Goldfeld's conjecture when $x^3+Ax+B$ is irreducible or splits completely over $\bbq$. The same holds in the partial $2$-torsion cases covered unconditionally by \cite[Theorem~2.3]{BC25}. In the remaining case $x^3+Ax+B=(x-r)Q(x)$, with $Q$ irreducible over $\bbq$, $Q(r)>0$, and $Q(r)\notin\bbq^2$, Browning and Chan obtain these limits under the weak Hall--Lang conjecture. We obtain the same moment limits under Goldfeld's conjecture, without assuming weak Hall--Lang.
\end{rmk}

The preceding results estimate moments of the number of integral points in the quadratic twist family. A finer question is how these moments behave when the count is restricted to a given height range.

For example, suppose that $t=3$. Le Boudec~\cite[Theorem~2]{LeBoudec2015} proved that, as $T\to\infty$,
\[T\ll_{A,B}\sum_{D\geq1}\lvert\{P\in E_D(\bbz)^*\:|\:H(P)\leq T\}\rvert\ll_{A,B}
\begin{cases} 
T(\log T)^4,&B\ne0,\\[2pt] 
T(\log T)^6,&B=0, 
\end{cases}\]
where the sum runs over all positive integers $D$, and $H(P)$ is the exponential naive height defined by 
\[H(P)=\max\{\lvert x(P) \rvert^{1/2},\lvert y(P) \rvert^{1/3}\}.\] 

Let $h$ be the absolute logarithmic height on $\overline{\bbq}$. Following~\cite{Choi}, define
\[\hat{h}(P)=\lim_{n\to\infty}\frac{h(x(2^nP))}{4^n}.\]
Note that $\hat{h}$ is not normalized by the factor $\frac12$.

For a positive function $T(D)$ on the signed squarefree integers with $\lvert D \rvert >D_0$, define
\[U_D(T)=\lvert\{P\in E_D(\bbz)\:|\:\hat{h}(P)>T(D)\}\rvert,\]
and
\[V_D(T)=\lvert\{P\in E_D(\bbz)\:|\:0<\hat{h}(P)\leq T(D)\}\rvert.\]

We first estimate moments of $U_D(T)$ over $\mathcal{D}_1(X)$. Write
\[\varphi_T(X)=\max_{D\in\mathcal{D}(X)}\left(\frac{\lvert D \rvert }{T(D)}\right)^2.\]

\begin{theorem}\label{thm:height-regions}
For every $\epsilon>0$, there exists $X_0(A,B,\epsilon)$ such that
\[\frac{1}{N(X)}\sum_{D\in\mathcal{D}_1(X)}U_D(T)^k\leq(4M)^kX^{-1+\epsilon}\varphi_T(X)\]
for all $X\geq X_0(A,B,\epsilon)$, every positive function $T(D)$, and every integer $k\geq1$.
\end{theorem}

We obtain a corresponding estimate over the full family $\mathcal{D}(X)$.

\begin{corollary}\label{cor:height-regions-full}
Let $L$ be as in Corollary~\ref{cor:full-family-moments}. For every $\epsilon>0$, there exists $X_0(A,B,\epsilon)$ such that
\[\frac{1}{N(X)}\sum_{D\in\mathcal{D}(X)}U_D(T)^k\leq(4M)^kX^{-1+\epsilon}\varphi_T(X)+\exp(Lk^2)\sqrt{\eta(X)}\]
for all $X\geq X_0(A,B,\epsilon)$, every positive function $T(D)$, and every integer $1\leq k\leq L^{-1}\log\log\log X$.
\end{corollary}

For $T(D)=K\lvert D \rvert ^{1/2+\delta}$, Theorem~\ref{thm:height-regions} gives the following corollary.

\begin{corollary}\label{cor:U-polynomial-cutoff}
Let $T(D)=K\lvert D \rvert ^{1/2+\delta}$, where $K\geq1$ and $0<\delta<1/2$. For every $\epsilon>0$, there exists $X_0(A,B,\epsilon)$ such that
\[\frac{1}{N(X)}\sum_{D\in\mathcal{D}_1(X)}U_D(T)^k\leq(4M)^kK^{-2}X^{-2\delta+\epsilon}\]
for all $X\geq X_0(A,B,\epsilon)$ and every integer $k\geq1$. For $L$ in Corollary~\ref{cor:full-family-moments}, we also have
\[\frac{1}{N(X)}\sum_{D\in\mathcal D(X)}U_D(T)^k
\leq(4M)^kK^{-2}X^{-2\delta+\epsilon}+\exp(Lk^2)\sqrt{\eta(X)}\]
for all $X\geq X_0(A,B,\epsilon)$ and every integer $1\leq k\leq L^{-1}\log\log\log X$.
\end{corollary}

We next estimate the first moment of $V_D(T)$. Le Boudec's counting argument~(\cite[Lemma~5]{LeBoudec2016} and \cite[Lemma~1]{LeBoudec2018}) gives the following bound for an arbitrary positive function $T(D)$. Write 
\[\psi_T(X)=\max_{D\in\mathcal{D}(X)}T(D).\]

\begin{theorem}\label{thm:V-arbitrary-cutoff}
There exists $X_0(A,B)$ such that
\[\frac1{N(X)}\sum_{D\in\mathcal D(X)}V_D(T)\ll_{A,B}\frac{\exp(2\psi_T(X))}{X}\]
for all $X\geq X_0(A,B)$ and every positive function $T(D)$.
\end{theorem}

Applying Theorem~\ref{thm:V-arbitrary-cutoff} to $T(D)=\kappa\log\lvert D\rvert$ gives the following corollary.

\begin{corollary}\label{cor:V-logarithmic-cutoff}
Let $T(D)=\kappa\log\lvert D\rvert$, where $0<\kappa<1/2$. Then there exists $X_0(A,B)$ such that
\[\frac{1}{N(X)}\sum_{D\in\mathcal D(X)}V_D(T)\ll_{A,B}X^{-1+2\kappa}\]
for all $X\geq X_0(A,B)$.
\end{corollary}

Le Boudec and Petit studied non-torsion rational points in the same height range. In our normalization of the canonical height, put
\[N_\kappa(X)=\sum_{\substack{0<D\leq X\\D\text{ squarefree}}}\lvert\{P\in E_D(\bbq)\:|\:0<\hat h(P)\leq\kappa\log D\}\rvert.\]
Le Boudec~\cite[Lemma~5]{LeBoudec2016} proved that, for every fixed $\kappa>1/4$,
\[N_\kappa(X)\ll_{A,B,\kappa}X^{2\kappa}.\]
Petit~\cite[Proposition~3.1]{Petit2022} proved the stronger estimate for $1/4<\kappa<2/7$,
\[N_\kappa(X)=c_{A,B,\kappa}X^{1/2}(\log X)^{\lambda_{A,B}}+O_{A,B,\kappa}(X^{1/2}(\log X)^{\lambda_{A,B}-1}),\]
where $c_{A,B,\kappa}>0$ and $\lambda_{A,B}$ is the number of irreducible factors of $x^3+Ax+B$ over $\bbq$. See Remark~\ref{rmk:LeBoudec-Petit} for details.

The rest of the paper is organized as follows. In Section~\ref{sec:notations}, we fix notation. In Section~\ref{sec:counting-moments}, we prove Theorem~\ref{thm:rank-one-moments} by combining the Gross--Zagier formula with lower bounds for linear forms in elliptic logarithms. In Section~\ref{sec:height-tails}, we use the height bounds from Section~\ref{sec:counting-moments} to estimate moments of $U_D(T)$. In Section~\ref{sec:low-height-moments}, we apply Le Boudec's counting argument to bound the first moment of $V_D(T)$.

\subsection*{AI declaration}
The author proposed using Goldfeld's conjecture to reduce the problem to twists of analytic rank one. The author also proposed using the Gross--Zagier formula and lower bounds for linear forms in elliptic logarithms. The detailed results were obtained through discussions with ChatGPT 6 Astra (OpenAI). The model also helped polish the manuscript. The author takes full responsibility for the content of the paper.

\section{Notations}\label{sec:notations}

In this paper, we fix an elliptic curve $E/\bbq$ defined by the Weierstrass equation
\[E:y^2=x^3+Ax+B,\qquad A,B\in\bbz.\]
For each nonzero squarefree integer $D$, write 
\[E_D:y^2=x^3+AD^2x+BD^3.\]
Let $N_E$ be the conductor of $E$, and let $L(E_D,s)$ be the Hasse--Weil $L$-function. Put
\[r_D=\rank E_D(\bbq),\qquad r_{\mathrm{an}}(E_D)=\operatorname{ord}_{s=1}L(E_D,s).\]
Write
\[t=\lvert E(\bbq)[2]\rvert-1\in\{0,1,3\},\qquad E_D(\bbz)^*=E_D(\bbz)\setminus E_D(\bbq)[2],\]
and
\[I_D=\lvert E_D(\bbz)\rvert,\qquad J_D=\lvert E_D(\bbz)^*\rvert.\]
Thus $I_D=J_D+t$.

Let $M>1$ and $D_0=D_0(A,B)$ be as in Section~\ref{sec:introduction}. For $\lvert D\rvert>D_0$, we have
\[I_D\leq M \cdot 4^{r_D},\qquad E_D(\bbq)_{\mathrm{tors}}=E_D(\bbq)[2].\]
Define
\[\mathcal{D}=\{D\in\bbz\:|\:D\text{ is squarefree},\:\lvert D\rvert>D_0\}\]
and 
\[\mathcal{D}_i=\{D\in\mathcal{D}\:|\:r_{\mathrm{an}}(E_D)=i\},\qquad i=0,1,\]
\[\mathcal E = \{D\in\mathcal{D}\:|\:r_{\mathrm{an}}(E_D) \geq 2\}.\]
For a positive variable $X$, define 
\[\mathcal{D}(X)=\{D\in\mathcal{D}\:|\:\lvert D\rvert\leq X\},\qquad N(X)=\lvert\mathcal{D}(X)\rvert \asymp X\]
and 
\[\mathcal{D}_i(X)=\{D\in\mathcal{D}(X)\:|\:r_{\mathrm{an}}(E_D)=i\},\qquad p_i(X) = \frac{\lvert \mathcal D_i(X) \rvert}{N(X)},\qquad i=0,1,\]
\[\mathcal E(X)=\{D\in\mathcal{D}(X)\:|\:r_{\mathrm{an}}(E_D) \geq 2\},\qquad \eta(X)=\frac{\lvert \mathcal E(X) \rvert}{N(X)}.\]

Let $h$ denote the absolute logarithmic height on $\overline{\bbq}$, and define the canonical height $\hat{h}$ by 
\[\hat h(P)=\lim_{n\to\infty}\frac{h(x(2^nP))}{4^n}.\]
Fix the isomorphism
\begin{equation}\label{eq:twisting-isomorphism}
\iota_D:E_D\longrightarrow E,\qquad (x,y)\longmapsto\left(\frac{x}{D},\frac{y}{D\sqrt D}\right)
\end{equation}
over $\bbq(\sqrt D)$. The canonical height $\hat{h}$ is invariant under $\iota_D$. Silverman's height comparison~\cite{Silverman1990}, applied to the fixed curve $E$, gives 
\begin{equation}\label{eq:fixed-curve-E-height}
\hat h(P)=h(x(P))+O_{A,B}(1),\qquad P \in E(\overline{\bbq}).
\end{equation}
This implies 
\begin{equation}\label{eq:fixed-curve-height}
    \hat h(P)=h\left(\frac{x(P)}{D}\right)+O_{A,B}(1),\qquad P \in E_D(\overline{\bbq}).
\end{equation}

By the results of Gross--Zagier and Kolyvagin~\cite{GrossZagier1986,Kolyvagin1990}, we have 
\[r_D=i \quad \text{whenever} \quad D\in\mathcal{D}_i,\qquad i=0,1.\] 
For $D \in \mathcal{D}_1$, let $G_D\in E_D(\bbq)$ be the generator of $E_D(\bbq)/E_D(\bbq)_{\mathrm{tors}}$, and put
\[g_D=\hat h(G_D).\]
For every $D \in \mathcal{D}$, define 
\[h_D = \max \{\hat h(P)\:|\:P\in E_D(\bbz)^*\}\]
if $E_D(\bbz)^*$ is nonempty and define $h_D=0$ if not.

Let $T(D)$ be an arbitrary positive function on $\mathcal D$. Define
\[U_D(T)=\lvert\{P\in E_D(\bbz)\:|\:\hat h(P)>T(D)\}\rvert,\]
and 
\[V_D(T)=\lvert\{P\in E_D(\bbz)\:|\:0<\hat h(P)\leq T(D)\}\rvert.\]
By our choice of $D_0$, 
\[U_D(T)+V_D(T)=J_D.\] 
Put
\[\varphi_T(X)=\max_{D\in\mathcal{D}(X)}\left(\frac{\lvert D\rvert}{T(D)}\right)^2,\qquad \psi_T(X)=\max_{D\in\mathcal{D}(X)}T(D).\]

\section{Moments of \texorpdfstring{$J_D$}{J\_D}}\label{sec:counting-moments}

In this section, we estimate moments of $J_D$. We first prove lower and upper bounds for $g_D$. We then use a lower bound for linear forms in elliptic logarithms to obtain an upper bound for $h_D$. Finally, we prove Theorem~\ref{thm:rank-one-moments} and Corollaries~\ref{cor:full-family-moments} and~\ref{cor:goldfeld-moments}.

We begin with a lower bound for $g_D$.

\begin{lemma}\label{lem:generator-height-lower-bound}
For every $D \in \mathcal{D}_1$, 
\[g_D \gg_{A,B} 1.\]
\end{lemma}
\begin{proof}
For each $D \in \mathcal{D}_1$, $\iota_D(G_D)$ is a non-torsion point on $E(\bbq(\sqrt D))$ with canonical height $g_D$. By Northcott's theorem, every non-torsion point on $E$ of degree $\leq 2$ has canonical height at least $c_{A,B}>0$. This proves the lemma.
\end{proof}

To obtain an upper bound for $g_D$, we first construct a non-torsion Heegner point and estimate its height.

\begin{lemma}\label{lem:auxiliary-heegner-point}
Let $E/\bbq$ be an elliptic curve of conductor $N_E$, and let $b$ be a fundamental discriminant satisfying
\[\lvert b \rvert>1,\qquad (b,2N_E)=1,\qquad r_{\mathrm{an}}(E_b)=1.\]
Then there exists a non-torsion Heegner point $P \in E_b(\bbq)$ satisfying 
\begin{equation}\label{eq:auxiliary-height-bound}
\hat h(P) \ll_{A,B} \sqrt{\lvert b\rvert}\lvert L'(E_b,1)\rvert.
\end{equation}
\end{lemma}
\begin{proof}
We first fix a finite set $\mathcal A$ of fundamental discriminants, depending only on $A,B$. For fundamental discriminants $b_1,b_2$ satisfying the hypotheses of the lemma, define
\[b_1\sim b_2\quad\Longleftrightarrow\quad b_1b_2>0\text{ and }b_1/b_2\in(\bbq_p^\times)^2\text{ for every prime }p\mid2N_E.\]
Let $\mathcal B$ consist of one representative from each of the finitely many equivalence classes. For each $\beta\in\mathcal B$, \cite[Theorem~(ii)]{BFH1990} gives a negative fundamental discriminant $\gamma$ such that every prime dividing $2N_E\beta$ splits in $\bbq(\sqrt\gamma)$ and
\[L((E_\beta)_\gamma,1)\neq0.\]
Put $\alpha=\beta\gamma$. The splitting conditions imply $(\gamma,2N_E\beta)=1$ and $\gamma\in(\bbq_p^\times)^2$ for every $p \mid 2N_E\beta$. Thus $\alpha$ is a fundamental discriminant such that 
\[\lvert \alpha \rvert>1,\qquad (\alpha,2N_E)=1,\qquad \alpha\beta<0,\qquad r_{\mathrm{an}}(E_\alpha)=0.\]
Let $\mathcal A$ be the set of these $\alpha$. Then $\mathcal A$ is a finite set depending only on $A,B$.

Now for given $b$, choose $\beta\in\mathcal B$ with $b\sim\beta$, and let $a\in\mathcal A$ be the corresponding $\alpha$. Then 
\[\lvert a \rvert>1,\qquad (a,2N_E)=1,\qquad ab<0,\qquad r_{\mathrm{an}}(E_a)=0,\]
and 
\[a/b\in(\bbq_p^\times)^2\text{ for every prime }p\mid2N_E.\]
Put
\[c=\gcd(a,b),\qquad d_K=\frac{ab}{c^2},\qquad K=\bbq(\sqrt{d_K}).\]
Then the integer $d_K$ is a negative fundamental discriminant, and every prime $p \mid 2N_E$ splits in $K$. Put $L=\bbq(\sqrt a,\sqrt b)$ and define 
$\sigma_a,\sigma_b \in \Gal(L/\bbq)$ by 
\begin{gather*}
    \sigma_a(\sqrt{a}) = -\sqrt{a},\qquad \sigma_a(\sqrt{b}) = \sqrt{b},\\
    \sigma_b(\sqrt{a}) = \sqrt{a},\qquad \sigma_b(\sqrt{b}) = -\sqrt{b}.
\end{gather*} 

We first construct a Heegner point $P^{\chi}$ over $L$. For $j\in\{a,b\}$, define the quadratic character
\[\chi_j:\Gal(L/\bbq)\longrightarrow\{\pm1\},\qquad \chi_j(\sigma)=\frac{\sigma(\sqrt j)}{\sqrt j}.\]
Since $\sqrt{ab}=c\sqrt{d_K}$, the restrictions of $\chi_a$ and $\chi_b$ to $\Gal(L/K)$ agree. Denote their common restriction by $\chi$. Thus $\chi$ is the nontrivial character of $\Gal(L/K)$. 

For each integer $f\geq1$, let $H_f$ be the ring class field of $\mathcal O_f=\bbz+f\mathcal O_K$. We claim that
\begin{equation}\label{eq:equivalence}
L\subseteq H_f\quad\Longleftrightarrow\quad c\mid f.
\end{equation}
The order $\mathcal O_c$ has discriminant $ab$. Classical genus theory and Artin reciprocity give $L\subseteq H_c$; see \cite[Chapter~I, \S2]{GKZ1987}. Conversely, suppose that $L\subseteq H_f$. Let $p \mid c$. Since $p$ is ramified in $\bbq(\sqrt a)$ and is unramified in $K$, it is ramified in $L/K$. Since $H_f/K$ is unramified outside $f$, $p \mid f$. As $c$ is squarefree, this gives $c\mid f$. 

By abuse of notation, we also write $\chi$ for the ring class character
\[\operatorname{Pic}(\mathcal O_c) \xrightarrow{\sim}\Gal(H_c/K) \rightarrow \Gal(L/K) \xrightarrow{\chi}\{\pm1\}.\]
The equivalence~\eqref{eq:equivalence} shows that $\chi$ has conductor $c$.

Fix a modular parametrization $\varphi:X_0(N_E)\longrightarrow E$ over $\bbq$ with $\varphi(\infty)=O$. For the usual Heegner points $P_{\mathfrak a} \in X_0(N_E)(H_c)$, define
\[P^{\chi}=\sum_{[\mathfrak a]\in\operatorname{Pic}(\mathcal O_c)}\chi([\mathfrak a])\varphi(P_{\mathfrak a})\in E(H_c).\]
For $\sigma\in\Gal(H_c/K)$, the Galois action on the Heegner points gives 
\[\sigma(P^{\chi})=\chi(\sigma)P^{\chi}.\]
This proves $P^{\chi} \in E(L)$ and 
\begin{equation}\label{eq:auxiliary-galois-action}
    \sigma_a\sigma_b(P^{\chi})=-P^{\chi}.
\end{equation}

We now construct $P \in E_b(\bbq)$ from $P^\chi \in E(L)$. Put
\[P_a=P^{\chi}+\sigma_a(P^{\chi}),\qquad P_b=P^{\chi}+\sigma_b(P^{\chi}).\]
The Galois action \eqref{eq:auxiliary-galois-action} implies 
\begin{gather*}
    \sigma_a(P_a)=P_a,\qquad \sigma_b(P_a)=-P_a, \\
    \sigma_a(P_b)=-P_b,\qquad \sigma_b(P_b)=P_b.
\end{gather*}
Via the isomorphism~\eqref{eq:twisting-isomorphism}, $P_a$ corresponds to $P \in E_b(\bbq)$ and $P_b$ corresponds to $T \in E_a(\bbq)$. Since $r_{\mathrm{an}}(E_a) = 0$, the results of Gross--Zagier and Kolyvagin~\cite{GrossZagier1986,Kolyvagin1990} give $\mathrm{rank}(E_a(\bbq))=0$, so $T$ is torsion. The Galois action \eqref{eq:auxiliary-galois-action} also implies 
\[P_a+P_b=2P^{\chi}.\]
Since canonical height is unchanged by torsion translation, we have 
\begin{equation}\label{eq:P-Pchi-heights}
    \hat h(P)=\hat h(P_a)=4\hat h(P^{\chi}).
\end{equation}

Finally, we estimate $\hat{h}(P)$ and show that $P$ is non-torsion. Applying the explicit Gross-Zagier formula \cite[Theorem~1.1]{CST2014} yields
\begin{equation}\label{eq:explicit-Gross-Zagier}
    \hat h(P^{\chi})=\frac{u^2\deg\varphi}{16\pi^2(f_E,f_E)_{\Gamma_0(N_E)}}\sqrt{\lvert d_K\rvert c^2}L'(E/K,\chi,1),
\end{equation}
where $u=[\mathcal O_c^\times:\{\pm1\}]$, $f_E$ is the normalized newform associated to $E$, and $(f_E,f_E)_{\Gamma_0(N_E)}$ is its Petersson norm. Artin formalism gives
\[L(E/K,\chi,s)=L(E_a,s)L(E_b,s).\]
Thus 
\begin{equation}\label{eq:L-derivative}
    L'(E/K,\chi,1)=L(E_a,1)L'(E_b,1)\neq 0.
\end{equation}
Combining \eqref{eq:P-Pchi-heights}, \eqref{eq:explicit-Gross-Zagier}, and \eqref{eq:L-derivative}, we have 
\[\hat{h}(P) = \frac{u^2\deg\varphi}{4\pi^2(f_E,f_E)_{\Gamma_0(N_E)}}\sqrt{\lvert ab\rvert}L(E_a,1)L'(E_b,1).\]
This implies $\hat{h}(P)>0$, so $P$ is non-torsion. Also, since $a \in \mathcal A$ and $\mathcal A$ depends only on $A,B$, \eqref{eq:auxiliary-height-bound} follows.
\end{proof}

We now apply this construction to bound $g_D$ in terms of $L'(E_D,1)$.

\begin{lemma}\label{lem:rank-one-regulator}
For every $D \in \mathcal{D}_1$, we have
\[g_D \ll_{A,B} \sqrt{\lvert D \rvert}\lvert L'(E_D,1) \rvert.\]
Moreover, there exists an absolute constant $0<\rho<1/2$ such that
\[g_D\ll_{A,B}\lvert D\rvert^{1-\rho}\]
for every $D\in\mathcal D_1$.
\end{lemma}
\begin{proof}
Let $N_E$ be the conductor of $E$, and let $S$ be the set of primes dividing $2N_E$. Write $D=db$, where $d$ is the product of $p \in S$ dividing $D$, and choose the sign of $d$ so that $b\equiv1\pmod4$. The finitely many cases with $b=1$ can be absorbed into the implied constant, so we assume $b\neq1$. Since $d$ is a product of primes in $S$, we have $(b,2N_{E_d})=1$. Thus $b$ is a fundamental discriminant satisfying 
\[\lvert b \rvert>1,\qquad (b,2N_{E_d})=1,\qquad r_{\mathrm{an}}((E_d)_b)=1.\]
Apply Lemma~\ref{lem:auxiliary-heegner-point} to $E_d$ and $b$ to obtain a non-torsion Heegner point $P\in (E_d)_b(\bbq)$ satisfying 
\[\hat h(P) \ll_{A,B,d} \sqrt{\lvert b\rvert}\lvert L'((E_d)_b,1)\rvert.\]
Since $(E_d)_b=E_D$ and $\lvert b \rvert \leq \lvert D \rvert$, we obtain
\[g_D\leq \hat h(P)\ll_{A,B,d}\sqrt{\lvert D \rvert}\lvert L'(E_D,1)\rvert.\]
The finiteness of the possible $d$ gives the asserted bound.

A standard derivative consequence of the subconvexity theorem~\cite[Theorem~1.1]{MV2010} gives an absolute constant $0<\rho<1/2$ such that
\[\lvert L'(E_D,1) \rvert \ll_{A,B} \lvert D \rvert^{1/2-\rho}.\]
Combining this with the first bound proves the second assertion.
\end{proof}

We recall David's lower bound for linear forms in elliptic logarithms, adapting Theorem~2.1 and the first remark on p.~11 of \cite{David1995} to our setting.

\begin{theorem}[David]\label{thm:david}
Let $K \hookrightarrow \bbc$ be a number field of degree $d$ and 
\[E:y^2=x^3+Ax+B,\qquad A,B\in\bbz,\]
be an elliptic curve over $\bbq$. Put
\[h=\max\{1,h(j_E),\log\max\{1,4\lvert A \rvert,4\lvert B \rvert\}\}.\]
Choose a period basis $\omega_1,\omega_2$ such that $\tau=\omega_2/\omega_1$ lies in the usual fundamental domain. Write $\Lambda=\omega_1\bbz+\omega_2\bbz$ and let $\wp(z)$ be the associated Weierstrass $\wp$-function. Define the uniformization map 
\[\phi:\bbc \longrightarrow E(\bbc),\qquad \phi(z)=
\begin{cases}
(\wp(z),\wp'(z)/2), & z\notin\Lambda,\\ 
O, & z\in\Lambda.
\end{cases}\]
Let $k \geq 1$ be an integer and choose nonzero $u_1,\ldots,u_k \in \bbc$ such that
\[\gamma_i:=\phi(u_i)\in E(K),\qquad 1\leq i \leq k.\]
For $\beta_0,\ldots,\beta_k\in K$, suppose that
\[\mathcal L=\beta_0+\beta_1u_1+\cdots+\beta_ku_k \neq 0.\]
Let $U,W,V_1,\ldots,V_k>1$ satisfy 
\begin{align*}
    \log U & \geq \max\{eh,h(\beta_0),\ldots,h(\beta_k)\}, \tag{D1}\label{eq:david-coefficients}\\
    \log V_i & \geq \max\left\{\frac{3}{2} \hat h(\gamma_i),h,\frac{3\pi\lvert u_i \rvert ^2}{d\lvert \omega_1 \rvert ^2\operatorname{Im}\tau}\right\},\quad 1 \leq i \leq k, \tag{D2}\label{eq:david-heights}\\
    e \leq W & \leq \min_{1 \leq i \leq k}\frac{e\lvert \omega_1 \rvert\sqrt{d(\log V_i)\operatorname{Im}\tau}}{\sqrt{3\pi}\lvert u_i \rvert }, \tag{D3}\label{eq:david-periods}
\end{align*}
and put
\[Y=\max\{0,\log\log V_1,\ldots,\log\log V_k\}.\]

Then 
\begin{align*}
    \log \lvert \mathcal L \rvert \geq & -C(k)d^{2k+2} \frac{\log U+\log(dW)+Y}{(\log W)^{2k+1}} \\
    &\times(\log\log U+h+\log(dW)+Y)^{k+1}\prod_{i=1}^k\log V_i \tag{D4}\label{eq:david-relaxed-bound}
\end{align*}
where
\[C(k)=2.9\cdot10^{6k+6}\cdot4^{2k^2}(k+1)^{2k^2+9k+12.3}.\]
\end{theorem}

We apply this theorem to bound $h_D$ in terms of $g_D$.

\begin{lemma}\label{lem:rank-one-elliptic-log-height}
For every $D \in \mathcal{D}_1$, we have 
\[h_D \ll_{A,B} \log \lvert D \rvert+g_D\log(1+g_D)^8.\]
\end{lemma}
\begin{proof}
It suffices to assume $E_D(\bbz)^*$ is nonempty. Let $P \in E_D(\bbz)^*$. Since $r_D=1$, write $P=nG_D+T_D$, where $n$ is a nonzero integer and $T_D$ is torsion. Put 
\[Q=\iota_D(P),\quad G=\iota_D(G_D),\quad T=\iota_D(T_D).\] 
Then $Q=nG+T$ and $\hat{h}(P) = \hat{h}(Q) = n^2g_D$. We have to prove 
\[n^2g_D \ll_{A,B} \log \lvert D \rvert+g_D\log(1+g_D)^8.\]
The case $\lvert n \rvert=1$ is immediate, so we assume $\lvert n \rvert \geq 2$. 

Put $K=\bbq(\sqrt D)$ and fix an embedding $K \hookrightarrow \bbc$. Choose a period basis $\omega_1,\omega_2$ such that $\tau=\omega_2/\omega_1$ lies in the usual fundamental domain, and let $\phi : \bbc \rightarrow E(\bbc)$ be the uniformization map. Choose elliptic logarithms $z_Q,z_G$ in the fundamental parallelogram 
\[\left\{a\omega_1+b\omega_2\:|\:\lvert a \rvert,\lvert b \rvert \leq 1/2\right\}.\] 
If $T \neq O$, choose $z_T$ in there as well, while if $T=O$, take $z_T=0$.

The relation $Q=nG+T$ gives
\[z_Q=nz_G+z_T+m_1\omega_1+m_2\omega_2\]
for some $m_1,m_2 \in \bbz$. Since $z_Q,z_G,z_T$ are all in the fundamental parallelogram, 
\[\lvert m_1 \rvert,\lvert m_2 \rvert \leq 1+\lvert n \rvert.\]
Note that the displayed linear form $z_Q$ is nonzero.

Now take $\mathcal L=z_Q$. Take 
\[k=4,\quad (u_1,u_2,u_3,u_4)=(z_G,z_T,\omega_1,\omega_2),\quad (\beta_0,\beta_1,\beta_2,\beta_3,\beta_4)=(0,n,1,m_1,m_2)\]
if $T \neq O$, and take 
\[k=3,\quad (u_1,u_2,u_3)=(z_G,\omega_1,\omega_2),\quad (\beta_0,\beta_1,\beta_2,\beta_3)=(0,n,m_1,m_2)\]
if $T=O$. Choose constants $C_1,C_2$, depending only on $A,B$, such that 
\[eh \leq \log C_1,\qquad \max_{1 \leq i \leq k}\left\{\frac{3}{2},h,\frac{3\pi\lvert u_i \rvert ^2}{d\lvert \omega_1 \rvert ^2\operatorname{Im}\tau}\right\} \leq C_2.\]
Finally take
\begin{equation}\label{eq:david-parameters}
\begin{aligned}
U&=C_1(1+\lvert n \rvert),\qquad W=e,\\
\log V_1&=C_2\max\{1,g_D\},\qquad \log V_i=C_2,\qquad 2 \leq i \leq k.
\end{aligned}
\end{equation}

We check the required conditions. First, 
\[eh \leq \log C_1,\qquad \max_{0\leq i\leq k}h(\beta_i)\leq\log(1+\lvert n \rvert)\]
proves \eqref{eq:david-coefficients}. Note that 
\[(\gamma_1,\gamma_2,\gamma_3,\gamma_4) = (G,T,O,O)\]
if $T \neq O$ and 
\[(\gamma_1,\gamma_2,\gamma_3) = (G,O,O)\]
if $T=O$. Since $\hat h(G)=g_D$ and $\hat h(T)=0$, \eqref{eq:david-heights} is proved. Finally, \eqref{eq:david-heights} with $W=e$ proves \eqref{eq:david-periods}.

All hypotheses of the theorem are now satisfied. Set 
\[b_n = \log(1+\lvert n \rvert),\quad \ell_D=\log(1+g_D).\]
By Lemma~\ref{lem:generator-height-lower-bound}, we have 
\[\max\{1,g_D\}\ll_{A,B}g_D,\qquad 1 \ll_{A,B}\ell_D.\]  
For the parameters in \eqref{eq:david-parameters}, we have
\[\log U \ll_{A,B} b_n,\]
\[\prod_{i=1}^k \log V_i=C_2^k\max\{1,g_D\}\ll_{A,B}g_D,\]
and
\[Y=\log C_2+\log\max\{1,g_D\}\ll_{A,B}\ell_D.\]
Since $d \leq 2$, $k \in \{3,4\}$, and $h \ll_{A,B} 1$, \eqref{eq:david-relaxed-bound} yields
\begin{equation}\label{eq:elliptic-log-bound}
-\log \lvert z_Q \rvert \ll_{A,B} g_D(b_n + \ell_D)(\log b_n+\ell_D)^5 \ll_{A,B} g_D\ell_D^6b_n(\log b_n)^5.
\end{equation}

We now note that $x(Q)=\wp(z_Q)$. Since $\wp$ has a double pole at the origin, $\lvert z \rvert^2 \lvert \wp(z) \rvert$ is bounded on the fundamental parallelogram. Hence, by \eqref{eq:elliptic-log-bound},
\[\log \max\{1, \lvert x(Q) \rvert\} \ll_{A,B} 1+ 2\max\{0,-\log \lvert z_Q \rvert\} \ll_{A,B} g_D\ell_D^6b_n(\log b_n)^5.\]
Since $x(Q) = x(P)/D$ and $x(P)$ is integral, we have 
\[h(x(Q)) \leq \log \lvert D \rvert + \log \max\{1, \lvert x(Q) \rvert\} \ll_{A,B} \log \lvert D \rvert + g_D\ell_D^6b_n(\log b_n)^5.\]
Applying \eqref{eq:fixed-curve-E-height} gives 
\[n^2g_D = \hat h(Q) \ll_{A,B} \log \lvert D \rvert + g_D\ell_D^6b_n(\log b_n)^5.\]
Dividing by $g_D$ gives 
\[n^2 \ll_{A,B} \frac{\log \lvert D \rvert}{g_D}+\ell_D^6b_n(\log b_n)^5.\]
Since $b_n(\log b_n)^5 \ll \lvert n \rvert^{1/2}$, there exists a constant $C_3$ depending only on $A,B$ such that 
\[n^2 \leq C_3\frac{\log \lvert D \rvert}{g_D}+C_3\ell_D^6\lvert n \rvert^{1/2}.\]
Thus 
\[\frac{n^2}{2} \leq C_3\frac{\log \lvert D \rvert}{g_D} \qquad \text{or} \qquad \frac{n^2}{2} \leq C_3\ell_D^6 \lvert n \rvert^{1/2}.\]
In the second case, 
\[\lvert n \rvert \leq (2C_3)^{2/3}\ell_D^4.\]
Thus in any case, 
\[n^2 \ll_{A,B} \frac{\log \lvert D \rvert}{g_D} + \ell_D^8.\]
Hence, 
\[n^2g_D \ll_{A,B} \log \lvert D \rvert +g_D\log(1+g_D)^8.\]
\end{proof}

The preceding bounds give a power saving upper bound for $h_D$.

\begin{theorem}\label{lem:empty-high-region}
There is an absolute constant $0<\nu<1/2$ such that 
\[h_D \ll_{A,B} \lvert D\rvert^{1-\nu}\]
for every $D\in\mathcal D_1$.
\end{theorem}
\begin{proof}
Let $\rho$ be as in Lemma~\ref{lem:rank-one-regulator} and put $\nu=\rho/2$.
Lemmas~\ref{lem:rank-one-regulator} and~\ref{lem:rank-one-elliptic-log-height} give
\[h_D\ll_{A,B}\log\lvert D\rvert+\lvert D\rvert^{1-\rho}\log^8\lvert D\rvert \ll_{A,B} \lvert D\rvert^{1-\nu}.\]
\end{proof}

We now use Theorem~\ref{lem:empty-high-region} to prove Theorem~\ref{thm:rank-one-moments}, Corollary~\ref{cor:full-family-moments}, and Corollary~\ref{cor:goldfeld-moments}.

\begingroup
\edef\restatementtheoremcounter{\number\value{theorem}}
\renewcommand{\thetheorem}{\ref*{thm:rank-one-moments}}
\renewcommand{\theHtheorem}{restatement.thm:rank-one-moments}
\begin{theorem}
For every $\epsilon>0$, there exists $X_0(A,B,\epsilon)$ such that
\[\frac{1}{N(X)}\sum_{D\in\mathcal{D}_1(X)}J_D^k \leq (4M)^k
\begin{cases} 
(\log X)^{-1/3+\epsilon},&t=0,\\[2pt] 
(\log X)^{-1/8+\epsilon},&t=1\text{ or }3 
\end{cases}\]
for all $X\geq X_0(A,B,\epsilon)$ and every integer $k\geq1$.
\end{theorem}
\setcounter{theorem}{\restatementtheoremcounter}
\endgroup
\begin{proof}
By the results of Gross--Zagier and Kolyvagin~\cite{GrossZagier1986,Kolyvagin1990}, we have $r_D=1$, so $J_D \leq 4M$ on $\mathcal{D}_1(X)$. Therefore, 
\[\frac1{N(X)}\sum_{D\in\mathcal{D}_1(X)}J_D^k\leq(4M)^k\frac{S_1(X)}{N(X)}\]
where 
\[S_1(X)=\lvert\{D\in\mathcal{D}_1(X)\:|\:J_D>0\}\rvert.\]
Hence, it suffices to prove that for every $\epsilon>0$,
\begin{equation}\label{eq:rank-one-support}
\frac{S_1(X)}{N(X)}\leq 
\begin{cases} 
(\log X)^{-1/3+\epsilon},&t=0,\\[2pt] 
(\log X)^{-1/8+\epsilon},&t=1\text{ or }3,
\end{cases}
\end{equation}
for all sufficiently large $X$, depending only on $A,B,\epsilon$.

If $t=0$ or $t=3$, \eqref{eq:rank-one-support} follows from \cite[Theorems~2.1 and~2.2]{BC25}, respectively. For $t=1$, write
\[x^3+Ax+B=(x-r)Q(x),\]
where $r \in \bbz$ and $Q$ is irreducible over $\bbq$. If $Q(r)<0$ or $Q(r) \in \bbq^2$, \eqref{eq:rank-one-support} follows from \cite[Theorem~2.3]{BC25}.

It remains to treat $Q(r)>0$ with $Q(r) \notin \bbq^2$. The integral change of variables $u=x-rD$ gives
\[y^2=u\bigl(u^2+3rDu+(3r^2+A)D^2\bigr).\]
Here $3r^2+A=Q(r)$. For each $D \in \mathcal{D}_1(X)$ with $J_D>0$, choose $P \in E_D(\bbz)^*$. By Theorem~\ref{lem:empty-high-region}, there exists an absolute constant $0<\nu<1/2$ such that
\[\hat h(P) \ll_{A,B} \lvert D\rvert^{1-\nu}.\]
The identity $u=x-rD$ and \eqref{eq:fixed-curve-height} give
\[\log \lvert u(P)\rvert \ll_{A,B} \hat h(P)+\log \lvert D \rvert \ll_{A,B} \lvert D\rvert^{1-\nu} \leq X^{1-\nu} = o(X(\log X)^{-99/8}).\]
Thus \cite[Theorem~8.1]{BC25} gives 
\[S_1(X) \ll_{A,B} X(\log X)^{-1/8}\log\log X,\]
which implies \eqref{eq:rank-one-support}.
\end{proof}

\begingroup
\edef\restatementtheoremcounter{\number\value{theorem}}
\renewcommand{\thetheorem}{\ref*{cor:full-family-moments}}
\renewcommand{\theHtheorem}{restatement.cor:full-family-moments}
\begin{corollary}
There exists a constant $L=L(A,B)>1$ with the following property. For every $\epsilon>0$, there exists $X_0(A,B,\epsilon)$ such that
\[\begin{aligned} 
\frac{1}{N(X)}\sum_{D\in\mathcal{D}(X)}J_D^k &\leq (4M)^k
\begin{cases} 
(\log X)^{-1/3+\epsilon},&t=0,\\[2pt] 
(\log X)^{-1/8+\epsilon},&t=1\text{ or }3 
\end{cases}\\ 
&\quad+\exp(Lk^2)\sqrt{\eta(X)} 
\end{aligned}\]
for all $X\geq X_0(A,B,\epsilon)$ and every integer $k$ satisfying $1\leq k\leq L^{-1}\log\log\log X$.
\end{corollary}
\setcounter{theorem}{\restatementtheoremcounter}
\endgroup
\begin{proof}
The twists in $\mathcal D_0(X)$ contribute zero, while Theorem~\ref{thm:rank-one-moments} bounds the contribution from $\mathcal D_1(X)$. It therefore remains to estimate the contribution from $\mathcal E(X)$.

Specializing Smith's theorem~\cite[Theorem~1.1]{Smith} to our setting, we obtain constants $a,b>0$, depending only on $A,B$, such that
\[\frac1{N(X)}\sum_{D\in\mathcal{D}(X)}4^{mr_D}\leq\exp(am^2)\]
for all sufficiently large $X$ and every integer $1\leq m\leq b\log\log\log X$.
Thus for every integer $k$ satisfying $2k \leq b\log\log\log X$, 
\begin{equation}\label{eq:even-integral-moments}
\frac1{N(X)}\sum_{D\in\mathcal D(X)}J_D^{2k}\leq M^{2k}\exp(4ak^2).
\end{equation}
For such integers $k$, the Cauchy--Schwarz inequality and~\eqref{eq:even-integral-moments} yield
\begin{align*}
    \frac1{N(X)}\sum_{D\in\mathcal E(X)}J_D^k &\leq \left(\frac1{N(X)}\sum_{D\in\mathcal{D}(X)}J_D^{2k}\right)^{1/2} \left(\frac{\lvert\mathcal E(X)\rvert}{N(X)}\right)^{1/2}\\
    &\leq M^k\exp(2ak^2)\sqrt{\eta(X)}\\ 
    &\leq\exp\bigl((2a+\log M)k^2\bigr)\sqrt{\eta(X)}.
\end{align*}
Choose a constant $L=L(A,B)>1$ satisfying 
\[L \geq \max\{2a+\log M,2/b\}.\]
Then 
\[\frac{1}{N(X)}\sum_{D\in\mathcal E(X)}J_D^k\leq\exp(Lk^2)\sqrt{\eta(X)}\]
for every integer $1\leq k\leq L^{-1}\log\log\log X$.
\end{proof}

\begingroup
\edef\restatementtheoremcounter{\number\value{theorem}}
\renewcommand{\thetheorem}{\ref*{cor:goldfeld-moments}}
\renewcommand{\theHtheorem}{restatement.cor:goldfeld-moments}
\begin{corollary}
Suppose that $\eta(X)\to0$ as $X\to\infty$. Then, 
\[\lim_{X\to\infty}\frac{1}{N(X)}\sum_{D\in\mathcal{D}(X)}J_D^k=0,\qquad \lim_{X\to\infty}\frac{1}{N(X)}\sum_{D\in\mathcal{D}(X)}I_D^k=t^k\]
for every integer $k\geq1$. In particular, both limits hold under Goldfeld's conjecture. 
\end{corollary}
\setcounter{theorem}{\restatementtheoremcounter}
\endgroup

\begin{proof}
The first limit follows from Corollary~\ref{cor:full-family-moments}. The second follows from $I_D=J_D+t$ and the binomial theorem.
\end{proof}

\section{Moments of \texorpdfstring{$U_D(T)$}{U\_D(T)}}\label{sec:height-tails}

In this section, we prove Theorem~\ref{thm:height-regions} and Corollaries~\ref{cor:height-regions-full} and~\ref{cor:U-polynomial-cutoff} using the height bounds from Section~\ref{sec:counting-moments}.

We begin with a second moment bound for $L'(E_D,1)$.

\begin{lemma}\label{lem:derivative-second-moment}
For every $\epsilon>0$, 
\[\sum_{D\in\mathcal{D}(X)}\lvert L'(E_D,1) \rvert ^2 \ll_{A,B,\epsilon} X^{1+\epsilon}.\]
\end{lemma}
\begin{proof}
As in the proof of Lemma~\ref{lem:rank-one-regulator}, write $D=db$, where $d$ ranges over a finite set depending only on $A,B$, and $b$ is a fundamental discriminant coprime to $2N_{E_d}$. By \cite[Theorem~3]{PP1997}, whose proof applies to fundamental discriminants of either sign,
\begin{equation}\label{eq:PPbound}
    \sideset{}{^*}\sum_{\lvert b \rvert \leq Y} \lvert L'((E_d)_b,1) \rvert^2 \ll_{A,B,d,\epsilon} Y^{1+\epsilon},
\end{equation}
where $*$ denotes summation over fundamental discriminants $b$ with $(b,N_{E_d})=1$. Since $\lvert b\rvert \leq \lvert D\rvert$ and only finitely many $d$ occur, summing \eqref{eq:PPbound} gives
\[\sum_{D\in\mathcal D(X)}\lvert L'(E_D,1)\rvert^2\ll_{A,B,\epsilon}X^{1+\epsilon}.\]
\end{proof}

Combining Lemma~\ref{lem:derivative-second-moment} with the height bounds in Section~\ref{sec:counting-moments} gives a weighted second moment bound for $h_D$.

\begin{lemma}\label{lem:weighted-height-moment}
For every $\epsilon>0$, there exists $X_0(A,B,\epsilon)$ such that
\[\frac{1}{N(X)}\sum_{D\in\mathcal{D}_1(X)}\frac{h_D^2}{\lvert D \rvert ^2}\leq X^{-1+\epsilon}\]
for all $X\geq X_0(A,B,\epsilon)$.
\end{lemma}
\begin{proof}
By Lemma~\ref{lem:rank-one-regulator}, there exists an absolute constant $0<\rho<1/2$ such that 
\[g_D\ll_{A,B}\lvert D\rvert^{1-\rho},\qquad \log(3+g_D)\ll_{A,B}\log\lvert D\rvert,\qquad D \in \mathcal D_1.\]
Lemmas~\ref{lem:rank-one-regulator} and~\ref{lem:rank-one-elliptic-log-height} then give
\begin{equation}\label{eq:hD2-estimate}
    \frac{h_D^2}{\lvert D \rvert ^2}\ll_{A,B}\frac{\log^2\lvert D\rvert}{\lvert D \rvert ^2}+\frac{\log^{16}\lvert D\rvert}{\lvert D \rvert }\lvert L'(E_D,1) \rvert ^2.
\end{equation}
By partial summation and Lemma~\ref{lem:derivative-second-moment},
\begin{equation}\label{eq:partial-summation}
    \sum_{D\in\mathcal D(X)}\frac{\lvert L'(E_D,1)\rvert^2}{\lvert D\rvert}\ll_{A,B,\epsilon}X^{\epsilon/2}.
\end{equation}
Combining \eqref{eq:hD2-estimate} and \eqref{eq:partial-summation}, we obtain
\[\sum_{D\in\mathcal D_1(X)}\frac{h_D^2}{\lvert D\rvert^2}\ll_{A,B,\epsilon}1+X^{\epsilon/2}\log^{16} X = o(X^{\epsilon}).\]
Since $N(X) \asymp X$, this proves the assertion.
\end{proof}

We now use Lemma~\ref{lem:weighted-height-moment} to prove Theorem~\ref{thm:height-regions} and Corollary~\ref{cor:height-regions-full}. Recall that
\[\varphi_T(X)=\max_{D\in\mathcal{D}(X)}\left(\frac{\lvert D\rvert}{T(D)}\right)^2.\]

\begingroup
\edef\restatementtheoremcounter{\number\value{theorem}}
\renewcommand{\thetheorem}{\ref*{thm:height-regions}}
\renewcommand{\theHtheorem}{restatement.thm:height-regions}
\begin{theorem}
For every $\epsilon>0$, there exists $X_0(A,B,\epsilon)$ such that
\[\frac{1}{N(X)}\sum_{D\in\mathcal{D}_1(X)}U_D(T)^k\leq(4M)^kX^{-1+\epsilon}\varphi_T(X)\]
for all $X\geq X_0(A,B,\epsilon)$, every positive function $T(D)$, and every integer $k\geq1$.
\end{theorem}
\setcounter{theorem}{\restatementtheoremcounter}
\endgroup

\begin{proof}
If $D\in\mathcal{D}_1(X)$, then $U_D(T)\leq J_D\leq4M$. Also, $U_D(T)>0$ implies $h_D>T(D)$. Hence, 
\[U_D(T)^k \leq (4M)^k\frac{h_D^2}{T(D)^2} \leq (4M)^k\varphi_T(X) \frac{h_D^2}{\lvert D \rvert^2}.\]
Applying Lemma~\ref{lem:weighted-height-moment} proves the theorem.
\end{proof}

\begingroup
\edef\restatementtheoremcounter{\number\value{theorem}}
\renewcommand{\thetheorem}{\ref*{cor:height-regions-full}}
\renewcommand{\theHtheorem}{restatement.cor:height-regions-full}
\begin{corollary}
Let $L$ be as in Corollary~\ref{cor:full-family-moments}. For every $\epsilon>0$, there exists $X_0(A,B,\epsilon)$ such that
\[\frac{1}{N(X)}\sum_{D\in\mathcal{D}(X)}U_D(T)^k\leq(4M)^kX^{-1+\epsilon}\varphi_T(X)+\exp(Lk^2)\sqrt{\eta(X)}\]
for all $X\geq X_0(A,B,\epsilon)$, every positive function $T(D)$, and every integer $1\leq k\leq L^{-1}\log\log\log X$.
\end{corollary}
\setcounter{theorem}{\restatementtheoremcounter}
\endgroup
\begin{proof}
The twists in $\mathcal D_0(X)$ contribute zero, while Theorem~\ref{thm:height-regions} bounds the contribution from $\mathcal D_1(X)$. On $\mathcal E(X)$, use $U_D(T)\leq J_D$ and the bound established in the proof of Corollary~\ref{cor:full-family-moments}. 
\end{proof}

We now apply Theorem~\ref{thm:height-regions} and Corollary~\ref{cor:height-regions-full} to $T(D)=K\lvert D\rvert^{1/2+\delta}$.

\begingroup
\edef\restatementtheoremcounter{\number\value{theorem}}
\renewcommand{\thetheorem}{\ref*{cor:U-polynomial-cutoff}}
\renewcommand{\theHtheorem}{restatement.cor:U-polynomial-cutoff}
\begin{corollary}
Let $T(D)=K\lvert D \rvert ^{1/2+\delta}$, where $K\geq1$ and $0<\delta<1/2$. For every $\epsilon>0$, there exists $X_0(A,B,\epsilon)$ such that
\[\frac{1}{N(X)}\sum_{D\in\mathcal{D}_1(X)}U_D(T)^k\leq(4M)^kK^{-2}X^{-2\delta+\epsilon}\]
for all $X\geq X_0(A,B,\epsilon)$ and every integer $k\geq1$. For $L$ in Corollary~\ref{cor:full-family-moments}, we also have
\[\frac{1}{N(X)}\sum_{D\in\mathcal D(X)}U_D(T)^k
\leq(4M)^kK^{-2}X^{-2\delta+\epsilon}+\exp(Lk^2)\sqrt{\eta(X)}\]
for all $X\geq X_0(A,B,\epsilon)$ and every integer $1\leq k\leq L^{-1}\log\log\log X$.
\end{corollary}
\setcounter{theorem}{\restatementtheoremcounter}
\endgroup
\begin{proof}
For $T(D)=K\lvert D \rvert ^{1/2+\delta}$, 
\[\varphi_T(X) \leq K^{-2}X^{1-2\delta}.\]
The assertions follow from Theorem~\ref{thm:height-regions} and Corollary~\ref{cor:height-regions-full}, respectively.
\end{proof}

\section{First moment of \texorpdfstring{$V_D(T)$}{V\_D(T)}}\label{sec:low-height-moments}

In this section, we apply Le Boudec's counting argument~(\cite[Lemma~5]{LeBoudec2016} and \cite[Lemma~1]{LeBoudec2018}) to $V_D(T)$. This gives Theorem~\ref{thm:V-arbitrary-cutoff} for an arbitrary positive function $T(D)$. We include the proof for completeness.

Recall that
\[\psi_T(X)=\max_{D\in\mathcal{D}(X)}T(D).\]

\begingroup
\edef\restatementtheoremcounter{\number\value{theorem}}
\renewcommand{\thetheorem}{\ref*{thm:V-arbitrary-cutoff}}
\renewcommand{\theHtheorem}{restatement.thm:V-arbitrary-cutoff}
\begin{theorem}
There exists $X_0(A,B)$ such that
\[\frac1{N(X)}\sum_{D\in\mathcal D(X)}V_D(T)\ll_{A,B}\frac{\exp(2\psi_T(X))}{X}\]
for all $X\geq X_0(A,B)$ and every positive function $T(D)$.
\end{theorem}
\setcounter{theorem}{\restatementtheoremcounter}
\endgroup
\begin{proof}
Put $H=\psi_T(X)$. For $D\in\mathcal D(X)$, let $P=(x,y) \in E_D(\bbz)$ satisfy $0<\hat{h}(P) \leq T(D)$. Setting $u=x/D$ and $v=y/D^2$, we obtain
\begin{equation}\label{eq:uv-Weierstrass-equation}
    Dv^2=u^3+Au+B,
\end{equation}
and \eqref{eq:fixed-curve-height} gives
\[h(u)=\hat h(P)+O_{A,B}(1)\leq H+O_{A,B}(1).\]
Thus there are $O_{A,B}(e^{2H})$ possible values of $u$. For each such $u$, \eqref{eq:uv-Weierstrass-equation} uniquely determines $D$, and there are at most two corresponding points $P$. Hence
\[\sum_{D\in\mathcal D(X)}V_D(T) \ll_{A,B} e^{2H}.\]
Dividing by $N(X) \asymp X$ completes the proof.
\end{proof}

\begin{rmk}\label{rmk:V-rational-points}
Since Le Boudec's counting argument counts all non-torsion rational points, Theorem~\ref{thm:V-arbitrary-cutoff} also holds with $V_D(T)$ replaced by
\[\lvert\{P\in E_D(\bbq)\:|\:0<\hat h(P)\leq T(D)\}\rvert.\]
\end{rmk}

For $T(D)=\kappa\log\lvert D\rvert$, we obtain the following corollary. 

\begingroup
\edef\restatementtheoremcounter{\number\value{theorem}}
\renewcommand{\thetheorem}{\ref*{cor:V-logarithmic-cutoff}}
\renewcommand{\theHtheorem}{restatement.cor:V-logarithmic-cutoff}
\begin{corollary}
Let $T(D)=\kappa\log\lvert D\rvert$, where $0<\kappa<1/2$. Then there exists $X_0(A,B)$ such that
\[\frac{1}{N(X)}\sum_{D\in\mathcal D(X)}V_D(T)\ll_{A,B}X^{-1+2\kappa}\]
for all $X\geq X_0(A,B)$.
\end{corollary}
\setcounter{theorem}{\restatementtheoremcounter}
\endgroup
\begin{proof}
Since $\psi_T(X)\leq\kappa\log X$, the assertion follows from Theorem~\ref{thm:V-arbitrary-cutoff}.
\end{proof}

\begin{rmk}\label{rmk:LeBoudec-Petit}
Let $T(D)=\kappa\log\lvert D\rvert$. For $\kappa>1/4$, Le Boudec's bound~\cite[Lemma~5]{LeBoudec2016} implies
\[\frac1{N(X)}\sum_{D\in\mathcal D(X)}V_D(T)\ll_{A,B,\kappa}X^{-1+2\kappa}.\]
For $1/4<\kappa<2/7$, Petit's asymptotic formula~\cite[Proposition~3.1]{Petit2022} implies the stronger bound
\[\frac1{N(X)}\sum_{D\in\mathcal D(X)}V_D(T)\ll_{A,B,\kappa}X^{-1/2}(\log X)^{\lambda_{A,B}},\]
where $\lambda_{A,B}$ is the number of irreducible factors of $x^3+Ax+B$ over $\bbq$. As in Remark~\ref{rmk:V-rational-points}, both bounds also hold with $V_D(T)$ replaced by 
\[\lvert\{P\in E_D(\bbq)\:|\:0<\hat h(P)\leq T(D)\}\rvert.\]
\end{rmk}

For $0<\kappa<1/4$, the canonical height lower bound gives a stronger conclusion.

\begin{corollary}\label{cor:V-subquarter-cutoff}
Let $T(D)=\kappa\log\lvert D\rvert$, where $0<\kappa<1/4$. Then there exists $D_0(A,B,\kappa)$ such that $V_D(T)=0$ for all $\lvert D\rvert > D_0(A,B,\kappa)$. Consequently, there exists a constant $C=C(A,B,\kappa)>1$ such that
\[\sum_{D\in\mathcal D}V_D(T) \leq C.\]
\end{corollary}
\begin{proof}
By \cite[Lemma~3.4]{Choi}, every non-torsion point $P\in E_D(\bbq)$ satisfies
\[\hat h(P)\geq\frac14\log\lvert D\rvert+O_{A,B}(1).\]
This proves the corollary.
\end{proof}

\end{document}